\documentclass[reqno,12pt]{amsart}
\usepackage[utf8]{inputenc}
\usepackage{cite}
\usepackage{graphicx,pdfsync, latexsym,amsfonts,amsbsy,color,subcaption,esint,mathtools,enumerate,nicefrac,bm}
\usepackage{amsmath,amssymb,amsthm,mathrsfs,dsfont}
\usepackage{hyperref}
\usepackage{booktabs}
\usepackage{multirow}
\usepackage[numbers,sort&compress]{natbib}
\hypersetup{
colorlinks=true,
linkcolor=blue,
filecolor=blue,
urlcolor=blue,
citecolor=blue,
}

\usepackage{tikz}
\usepackage{chngcntr}
\usepackage{tabulary}
\usepackage{colortbl}
\usepackage{tzplot}
\usetikzlibrary{calc,angles,quotes,arrows.meta,intersections}
\usepackage{pgfplots}
\pgfplotsset{compat=1.17}
\usepackage{xcolor}

\usepackage{relsize}
\usepackage{caption}
\usepackage{float}
\usepackage{mathrsfs}
\restylefloat{table}

\usepackage{enumitem}
\setitemize{itemsep=0.4em}
\setenumerate{itemsep=0.5em}

\usepackage[utf8]{inputenc}
\usepackage[T1]{fontenc}
\usepackage[top=1.1in, bottom=1in, left=1in, right=1in]{geometry}
\DeclareMathOperator{\sgn }{sign}

\newtheorem{theo}{Theorem}[section]
\newtheorem{lemm}{Lemma}[section]

\newtheorem{rema}{Remark}[section]

\numberwithin{equation}{section}

\usepackage{times}
\usepackage{setspace}

\newcommand{\R}{\mathbb{R}}

\allowdisplaybreaks[1]

\begin{document}
	\title[The Cauchy Problem for the Dispersive HS Equation]{Global solutions and blow-up phenomena for the Dispersive Hunter-Saxton Equation on the Line and the Circle}

\author{Qiaojie Dong}
\address[Q. Dong]{School of Information Management and Mathematics, Jiangxi University of Finance and Economics, China.}
\email{15179017604@163.com}

\author{Min Li}
\address[M. Li]{School of Information Management and Mathematics, Jiangxi University of Finance and Economics, China.}
\email{limin@jxufe.edu.cn (Corresponding author)}

\date{}

\maketitle
\begin{abstract}
This paper is devoted to the Cauchy problem for the integrable dispersive Hunter-Saxton equation. We derive a novel low-order conserved quantity yielding a sharp $L^{\infty}$ bound on solutions over $\mathbb{R}$, thereby enabling the first long-time analysis of this equation on the real line. In particular, we establish a finite-time blow-up result on $\mathbb{R}$ and global existence under a sign-preserving condition on the initial data. In the periodic setting, global strong solutions are constructed directly via two higher-order conserved quantities arising from the associated sinh-Gordon solution.
\end{abstract}
\noindent{Keywords:} dispersive Hunter-Saxton equation, global solutions, blow-up, Cauchy problem.\\
{\it Mathematics Subject Classification 2020}: 35Q51, 35Q53, 35G25, 35B44, 35Q35.	

\section{Introduction}
	In this paper, we consider the Cauchy problem for the integrable dispersive Hunter-Saxton (dHS) equation
	 \begin{equation}
	\begin{cases}
		u_{xt} = u + 2uu_{xx} + u_x^2, & x\in\mathbb{K},\ t>0, \\
		u(x,t)\big|_{t=0} = u_0, & x\in\mathbb{K}.
	\end{cases}\label{1.1}
	\end{equation}
Here the spatial domain $\mathbb{K}$ denotes either the real line $\mathbb{R}$ or the circle $\mathbb{S}:=\mathbb{R} / \mathbb{Z}$. Introduced by Hone \cite{hone2018generalizations}, Equation \eqref{1.1} is completely integrable and equivalent to the Hunter-Saxton (HS) equation with linear dispersion
	 \begin{equation}
    (u_t+uu_x)_x=\frac{u_x^2}{2}+\gamma u.\label{1.2}
\end{equation}
Specifically, the transformation $u \mapsto -2u$ with $\gamma = 1$ maps \eqref{1.2} directly to \eqref{1.1}. Hunter-Saxton equation arises naturally as the high-frequency limit of the Camassa-Holm (CH) equation.  Let us recall the CH equation with linear dispersion, which is given by
\begin{equation}\label{che}
m_t + u m_x + 2 u_x m + \gamma u_x = 0,\quad m=u-u_{xx}.
\end{equation}
 Applying the scaling transformation
\[
x \longmapsto \epsilon\, x, \quad t \longmapsto \epsilon^{-1} t, \quad u \longmapsto \epsilon^2 u
\]
to the CH equation yields
\[
\left( \epsilon^2 u - u_{xx} \right)_t +u( \epsilon^2 u - u_{xx} ) _x +2u_x(\epsilon^2 u - u_{xx})+\gamma{u_x} = 0.
\]
Expanding perturbatively in powers of the small parameter $\epsilon$,
\[
u(t, x) = v(t, x) + \epsilon v_1(t, x) + \epsilon^2 v_2(t, x) + \cdots,
\]
one finds that the leading term $v(t, x)$ satisfies
	\[
    v_{xxt}+vv_{xxx}+2v_{x}v_{xx}-\gamma v_{x}=0,
    \]
 integrating with respect to $x$ shows that $v$ is governed by the HS equation with linear dispersion.

The Camassa-Holm equation \eqref{che}, originally derived to model the unidirectional propagation of shallow water waves \cite{fuchssteiner1981symplectic,camassa1993integrable} (see also \cite{constantin2009hydrodynamical,johnson2002camassa}), has been studied extensively owing to its rich mathematical structure. In particular, it possesses an infinite hierarchy of conservation laws, complete integrability \cite{fuchssteiner1981symplectic,fisher1999camassa,camassa1993integrable}, and peaked soliton (peakon) solutions \cite{constantin2006inverse,fuchssteiner1981symplectic,cao2004traveling}. A defining characteristic of the CH equation is the phenomenon of wave breaking, whereby solutions remain globally bounded while their spatial derivatives blow up in finite time \cite{constantin2000existence,constantin1998wave,constantin2000blow,gui2013wave,constantin1998global,li2000well}. The Cauchy problem for the CH equation has been shown to be locally well-posed in the Besov spaces $B_{p,r}^{s}$ for $s>\max(1+\frac{1}{p},\frac{3}{2})$ \cite{constantin1998well,danchin2001few,li2016remarks}, while recent work has established ill-posedness in critical Besov spaces \cite{li2025ill}. Refined wave-breaking criteria and the stability of periodic peakons have also been the subject of recent investigation \cite{guo2025local,wang2025orbital}.

The original HS equation, corresponding to the case of \eqref{1.2} in the absence of the linear dispersion term (\(\gamma=0\)), was first introduced by Hunter and Saxton in 1991 \cite{hunter1991dynamics}. This model was proposed to describe the propagation of orientation waves in nematic liquid crystals and possesses integrable features similar to the CH equation\cite{hunter1994completely}. Its well-posedness theory requires delicate functional-analytic arguments; local well-posedness has been established in mixed spaces combining Lebesgue and Besov norms \cite{ye2020cauchy,ye2022global}, alongside sharp ill-posedness and norm inflation results in spaces lacking $\dot{H}^{1}(\mathbb{R})$ regularity \cite{guo2024sharp}. As with the CH equation, the HS equation exhibits finite-time singularities in the derivative of the solution \cite{antonio2019lipschitz,ye2020cauchy,yin2004structure}. The structure and regularity of conservative solutions have been characterized in detail \cite{dai1998transformations,gao2022regularity}. The equation also admits deep geometric connections to other integrable systems, including transformations linking the HS hierarchy to both the CH hierarchy and the sinh-Gordon equation \cite{dai1998transformations,gao2022regularity}.

As a fundamental model among integrable shallow water equations, the dispersive Hunter-Saxton equation retains complete integrability \cite{hone2018generalizations}, an infinite sequence of conservation laws, and peakon solutions \cite{li2017blow,ai2023well}. In the periodic setting, local well-posedness was first established in $H^{s}(\mathbb{S})$ for $s>3/2$ via the theory of Kato, while global existence and traveling wave solutions were obtained through energy methods and sign-preserving properties \cite{ye2022global,li2017blow}. Furthermore, precise blow-up criteria have been rigorously determined by means of conserved quantities and the Gagliardo--Nirenberg inequality \cite{jiang2022blow}. Recent advances in low-regularity theory have extended the uniqueness of weak solutions from the classical space $C([0,T]; H^{s}(\mathbb{S}))\cap C^{1}([0,T]; H^{s-1}(\mathbb{S}))$ down to $C_{w}([0,T]; H^{7/6}(\mathbb{S}))$ \cite{ye2025uniqueness}. These results, together with the construction of global admissible conservative solutions via modified energy and frequency envelope techniques \cite{ye2021global,ai2023well}, have substantially clarified the dynamical behavior of the dHS equation.

Despite this progress, the Cauchy problem for Equation \eqref{1.1} on the real line requires further rigorous investigation. In the present paper, we first establish local well-posedness for initial data in $H^{s}(\mathbb{R})$ with $s>3/2$. We then construct a formal correspondence between the dHS equation and the sinh-Gordon and cosh-Gordon equations, from which we derive a sequence of associated conservation laws. Leveraging these conserved quantities, we prove finite-time blow-up on the real line and establish sufficient conditions for the existence of global strong solutions on both the whole real line and the periodic domain.

\vskip 1.5cm

\section{Preliminaries}
\noindent In this section, we introduce essential definitions, notations, and preliminary lemmas that will be used throughout the paper.

For any tempered distribution $f \in \mathcal{S}'(\mathbb{R})$, the Fourier transform and its inverse are defined by
\[
(\mathcal{F}f)(\xi) = \hat{f}(\xi) = \frac{1}{\sqrt{2\pi}} \int_{\mathbb{R}} e^{-ix\xi} f(x)\,dx,\quad \xi \in \mathbb{R},
\]
\[
(\mathcal{F}^{-1}f)(x) = \check{f}(x) = \frac{1}{\sqrt{2\pi}} \int_{\mathbb{R}} e^{ix\xi} f(\xi)\,d\xi,\quad x \in \mathbb{R}.
\]
For $s\in\mathbb{R}$, the nonhomogeneous Sobolev space $H^{s}(\mathbb{R})$ is defined as the set of all $f\in\mathcal{S}^{\prime}(\mathbb{R})$ such that
\[
H^s(\mathbb{R}) = \left\{ f \in \mathcal{S}'(\mathbb{R}) :\ f \in L^2_{\text{loc}}(\mathbb{R}),\ \|f\|_{H^s}^2 = \int_{\mathbb{R}} \left(1 + |\xi|^2\right)^s |\hat{f}(\xi)|^2 d\xi < \infty \right\}.
\]
We begin by examining the associated initial value problem on the real line \(\R\)
\begin{equation}
\begin{cases}
(u_{t}-2u\partial_{x}u)_{x}=u-u_{x}^{2},&t>0,\ x\in\mathbb{R},\\ \lim_{|x|\to\infty}u(t,x)=0,&t>0,\\ u(x,0)=u_{0}(x),&x\in\mathbb{R}.
\end{cases}
\label{eq:2.1}
\end{equation}
In contrast to the original equation \eqref{1.1}, in \eqref{eq:2.1} we assume that the solution and its derivatives decay at infinity. This decay condition ensures that the antiderivative of the right-hand side remains well-defined within the relevant Sobolev spaces on $\mathbb{R}$. Integrating the main equation in \eqref{eq:2.1} from $-\infty$ to $x$ allows us to recast it as the following transport-type equation:
\begin{equation}
\begin{cases}
u_{t}-2uu_{x}=\partial_{x}^{-1}(u-u_{x}^{2}),&t>0,\ x\in\mathbb{R},\\ \lim_{|x|\to\infty}u(t,x)=0,&t>0,\\ u(x,0)=u_{0}(x),&x\in\mathbb{R}.
\end{cases}
\label{eq:2.2}
\end{equation}
\noindent Here, the antiderivative operator is defined as $\partial_x^{-1}f(x) := \displaystyle\int_{-\infty}^x f(y)\, dy$.

        \noindent\textbf{Definition 2.1}[Global Strong Solution On \(\R\)]
Let $u_0 \in H^s(\mathbb{R})$ with $s > \frac{3}{2}$. We say that $u \in \mathcal{C}([0, T]; H^s(\mathbb{R})) \cap \mathcal{C}^1([0, T]; \dot{H}^{s-1}(\mathbb{R}))$ is a strong solution to problem \eqref{1.1} if
\[
   u(t) = e^{t D^{-1}} u_0 + \int_0^t e^{(t-\tau)D^{-1}} \left( 2u u_x - \partial_x^{-1}(u_x^2) \right)(\tau)\, d\tau,
\]
where $D^{-1}$ is a quasi-differential operator defined by $\mathcal{F}^{-1} \left( e^{\frac{t}{i\xi}} f \right) = e^{D^{-1}} f$.

It follows from the definition that a strong solution to \eqref{1.1} also satisfies the equation in the distributional sense.

\begin{lemm}[Commutator Estimates]\label{lem2.1}\cite{kato1988commutator} Assume $s > 0$, $v \in H^s(\mathbb{R}) \cap W^{1,\infty}(\mathbb{R})$, and $w \in H^{s-1}(\mathbb{R}) \cap L^\infty(\mathbb{R})$. Denote $\Lambda^s = \left(1 - \partial_x^2\right)^{\frac{s}{2}}$. Then
\[
\|\Lambda^s(vw) - v\Lambda^s w\|_{L^2} \leq C\left(\|\Lambda^s v\|_{L^2}\|w\|_{L^\infty(\mathbb{R})} + \|v_x\|_{L^\infty}\|\Lambda^{s-1} w\|_{L^2}\right).
\]
\end{lemm}		

\begin{theo}[Local Well-Posedness on $\mathbb{S}$]\label{theo.2.1}\cite{li2017blow}
    Let $u_0 \in H^r(\mathbb{S})$ with $r > \frac{3}{2}$. Suppose that \(u_0\) satisfies the following zero-mean condition:
\[
\int_0^1 \bigl(u_0 - (\partial_x u_0)^2\bigr)\, dx = 0.
\]

\noindent Then there exists a maximal existence time \(T = T(u_0) > 0\) and a unique solution \(u\) to \eqref{1.1} such that
\[
u = u(\cdot, u_0) \in C\bigl([0, T); H^r(\mathbb{S})\bigr) \cap C^1\bigl([0, T); H^{r-1}(\mathbb{S})\bigr).
\]

\noindent Moreover, the solution depends continuously on the initial data; that is, the mapping
\[
u_0 \mapsto u(\cdot, u_0): H^r(\mathbb{S}) \to C\bigl([0, T); H^r(\mathbb{S})\bigr) \cap C^1\bigl([0, T); H^{r-1}(\mathbb{S})\bigr)
\]
is continuous. Furthermore, for \(t \in [0, T)\) the following quantity is conserved:
\[
\int_0^1 \bigl(u - u_x^2\bigr)(t, x)\, dx = \int_0^1 \bigl(u_0 - (\partial_x u_0)^2\bigr)\, dx = 0.
\]
\end{theo}

Regarding the following two lemmas, in the periodic case $\mathbb{K} = \mathbb{S}$, the blow-up criterion for \eqref{1.1} and the sign-preserving property of the momentum $m = 1 + 4u_{xx}$ have already been established in \cite{li2017blow}. Since the case on the real line $\mathbb{R}$ is entirely analogous to that on the periodic domain $\mathbb{S}$, we omit the proof here. The interested reader is referred to \cite{li2017blow} for further details.

\begin{lemm}[The Blow-up Criterion]\label{lem2.2}
				Let \( u_0(x) \in H^r(\mathbb{K})\) with \(r\geq2\), and let \( T \) be the maximal existence time of the solution \( u(x,t) \) to \eqref{1.1} with initial data \( u_0(x) \). Then the corresponding solution blows up in finite time if and only if
				\[
				\limsup_{t \uparrow T} \sup_{x \in \mathbb{R}} u_x(x,t) = +\infty.
				\]
		\end{lemm}

    \begin{lemm}[The Sign-preserving Property]\label{lem2.3}
		Let \( u_0(x) \in H^r(\mathbb{K})\) with \(r\geq2\). Assume that \( m_0(x) = 1 + 4u_{0,xx}(x) > 0 \) for all \( x\in\mathbb{R} \), and let \( T \) be the maximal existence time of the solution \( u(x,t) \) to \eqref{1.1} with initial data \( u_{x}(0) \). Then
			\[
			m(x,t) = 1 + 4u_{xx}(x,t) > 0, \quad \forall\, (x,t)\in\mathbb{R}\times[0,T).
			\]
		\end{lemm}

\vskip 1.5cm

        \section{Local well-posedness on the line}
        In this section, we establish local well-posedness for the Cauchy problem associated with the dispersive Hunter-Saxton equation \eqref{1.1} on \(\R\).
        \begin{theo}\label{theo.3.1}
 
Let $u_0 \in H^r(\mathbb{R}) $ with $r > \frac{3}{2}$. Then there exists a maximal existence time $T = T(u_0) > 0$ and a unique solution $u$ to \eqref{eq:2.2} such that
\[
u \in C([0,T); H^r(\mathbb{R})) \cap C^1([0,T); \dot{H}^{r-1}(\mathbb{R})).
\]
Furthermore, the solution depends continuously on the initial data; that is, the data-to-solution map
\[
u_0 \mapsto u(\cdot, u_0): H^r(\mathbb{R}) \to C([0,T); H^r(\mathbb{R})) \cap C^1([0,T); \dot{H}^{r-1}(\mathbb{R}))
\]
is continuous. 
\end{theo}             

\begin{proof} We shall proceed in three steps to establish existence, uniqueness, and continuous dependence, respectively. The proof adapts the methodology presented in \cite{guo2025blow}.

   \noindent \textbf{Step 1. Existence.} The reformulated Cauchy problem \eqref{eq:2.2} reads
    \[
    u_t - 2uu_x = \partial_x^{-1}(u - u_x^2).
    \]
    Using the pseudo differential relation $\partial_x^{-1} f = \mathcal{F}^{-1}(\frac{1}{i\xi}\hat{f})$, the equation expressed in Fourier space takes the form
    \begin{equation}\label{ptu}
    \hat{u}_t - \frac{1}{i\xi}\hat{u} = \mathcal{F}(2uu_x) - \frac{1}{i\xi}\mathcal{F}(u_x^2).
	\end{equation}
    By Duhamel's principle, the integral equation for $u$ is given by
    \begin{equation}
    u(t) = e^{t\partial_x^{-1}} u_0 + \int_0^t e^{(t-\tau)\partial_x^{-1}} \left( 2u u_x - \partial_x^{-1}(u_x^2) \right)(\tau)\, d\tau,\label{3.2com}
    \end{equation}
    where the symbol of the operator $e^{t\partial_x^{-1}}$ is $e^{\frac{t}{i\xi}}$, which satisfies $|e^{\frac{t}{i\xi}}| = 1$ for all $\xi \in \mathbb{R} \setminus \{0\}$.
    
    \noindent Next, we establish the uniform boundedness of the $H^r(\mathbb{R})$ norm for $t > 0$. Following the definition of the $H^{r}(\mathbb{R})$ space, we decompose the norm into low-frequency and high-frequency components:
    \[
    \begin{aligned}
       \|u\|_{H^r}^2 &= \int_{|\xi|\le 1} (1+|\xi|^2)^r |\hat{u}|^2\, d\xi + \int_{|\xi|> 1} (1+|\xi|^2)^r |\hat{u}|^2\, d\xi\\
       &:= \|u\|_{H^r{(|\xi|\le 1)}}^2 + \|u\|_{H^r{(|\xi|> 1)}}^2 .
    \end{aligned}
    \]
    
    \noindent For the low-frequency component $\|u\|_{H^r{(|\xi|\le 1)}}^2$, applying the Minkowski integral inequality to \eqref{3.2com} restricted to $|\xi|\le1$ yields
\[
\|u(t)\|_{H^r {(|\xi|\le 1)}}^2 \le 2 \|u_0\|_{H^r{(|\xi|\le 1)}}^2 + C \int_0^t \| 2u u_x - \partial_x^{-1}(u_x^2) \|_{H^r{(|\xi|\le 1)}}^2\, d\tau.
\]
Since $r > 3/2$, the space $H^r$ forms a Banach algebra. Consequently, we deduce
\begin{align*}
    \|u(t)\|_{H^r{(|\xi|\le 1)}}^2 &\le \|u_0\|_{H^r{(|\xi|\le 1)}}^2 + C \int_0^t \| 2u u_x \|_{H^r{(|\xi|\le 1)}}^2+\| \partial_x^{-1}(u_x^2)\|_{H^r{(|\xi|\le 1)}}^2\, d\tau\\
    &\le \|u_0\|_{H^r{(|\xi|\le 1)}}^2 + C \int_0^t\|u\|_{H^r{(|\xi|\le 1)}}^2\|u_x\|_{H^r{(|\xi|\le 1)}}^2 +\|u_x^2\|_{H^{r-1}{(|\xi|\le 1)}}^2\, d\tau\\
    &\le\|u_0\|_{H^r{(|\xi|\le 1)}}^2 + C \int_0^t\|u\|_{H^r{(|\xi|\le 1)}}^2\|u_x\|_{H^r{(|\xi|\le 1)}}^2 +\|u_x\|_{H^{r-1}{(|\xi|\le 1)}}^4\, d\tau\\
     &\le\|u_0\|_{H^r{(|\xi|\le 1)}}^2 + C \int_0^t\|u\|_{H^r{(|\xi|\le 1)}}^2\|u\|_{H^{r+1}{(|\xi|\le 1)}}^2 +\|u\|_{H^{r}{(|\xi|\le 1)}}^4\, d\tau\\
    &\le \|u_0\|_{H^r}^2 + C \int_0^t \|u(\tau)\|_{H^r}^4\, d\tau.
\end{align*}
\noindent For the high-frequency component $\|u\|_{H^r{(|\xi|> 1)}}^2$, we employ standard energy methods. Differentiating the squared norm with respect to time gives
\[
\frac{1}{2} \frac{d}{dt} \|u\|_{H^r{(|\xi|> 1)}}^2= \left\langle (1+|\xi|^2)^r \hat{u}, \hat{u}_t \right\rangle_{|\xi|>1}.
\]
Substituting $u_t = \partial_x^{-1}u + 2uu_x - \partial_x^{-1}u_x^2$, we expand the inner product as
\begin{align*}
  {\langle \Lambda^r u, \Lambda^r \partial_x^{-1} u \rangle}+ {\langle \Lambda^r u, \Lambda^r (2uu_x) \rangle}- {\langle \Lambda^r u, \Lambda^r \partial_x^{-1} u_x^2 \rangle}:=I +II +III,
\end{align*}
where $\Lambda^r = (1-\partial_x^2)^{r/2}$.

\noindent For term $I$, since $|\frac{1}{\xi}| < 1$ when $|\xi| > 1$, we have
\[
|I| \le \|u\|_{{H^r}{(|\xi|>1)}} \|\partial_x^{-1} u\|_{{H^r}{(|\xi|>1)}}  \le \|u\|_{{H^r}{(|\xi|>1)}} ^2.
\]
For term $II$, integrating by parts and subsequently applying the commutator estimate in Lemma \ref{lem2.1} together with the Sobolev embedding $H^r(\mathbb{R})\hookrightarrow H^{r-1}(\mathbb{R})\hookrightarrow L^\infty$, we obtain
\begin{align*}
  |II|&= |\langle \Lambda^r u, 2u \partial_x \Lambda^r u \rangle_{|\xi|>1} + \langle \Lambda^r u, [\Lambda^r, 2u] \partial_x u \rangle_{|\xi|>1}|\\
  &\le \|u_x\|_{L^\infty} \|u\|_{H^r}^2 + C (\|u_x\|_{L^\infty} \|\Lambda^{r-1} u_x\|_{L^2} + \|\Lambda^r u\|_{L^2} \|u_x\|_{L^\infty})\\
  &\le C \|u\|_{H^r}^3.
\end{align*}
\noindent For term $III$, a direct application of the Cauchy--Schwarz inequality and Sobolev embedding yields
\begin{align*}
    |III| &\le \|\Lambda^r u\|_{L^2(|\xi|>1)}\|\Lambda^r \partial_x^{-1} u_x^2\|_{L^2(|\xi|>1)}\\
&\le  \|u\|_{{H^r}{(|\xi|> 1)}}\|u_x^2\| _{H^{r-1}{(|\xi|> 1)}}\\
    &\le \|u\|_{H^r} (C \|u\|_{H^r}^2) = C \|u\|_{H^r}^3.
\end{align*}

\noindent Combining the estimates for $I$, $II$, and $III$, we deduce
\begin{align*}
    \|u(t)\|_{{H^r}(|\xi|>1)}^2 \le \|u_0\|_{H^r}^2 + C \int_0^t (\|u(\tau)\|_{H^r}^2 + \|u(\tau)\|_{H^r}^3 )\, d\tau.
\end{align*}
\noindent Combining the low- and high-frequency bounds yields the total norm estimate
\[
\|u(t)\|_{H^r}^2 \le \|u_0\|_{H^r}^2 + C \int_0^t (\|u(\tau)\|_{H^r}^2 + \|u(\tau)\|_{H^r}^3 + \|u(\tau)\|_{H^r}^4)\, d\tau.
\]
Setting $y(t) = \|u(t)\|_{H^r}^2$, we obtain $y(t) \le y(0) + C \int_0^t P(y(\tau))\, d\tau$, where $P$ is a polynomial with positive coefficients. An application of Gr\"{o}nwall's inequality guarantees the existence of a time $T>0$, depending only on $\|u_{0}\|_{H^{r}}$, such that $y(t)$ remains finite on $[0, T]$. The local existence of a solution in $C([0,T);H^{r}(\mathbb{R}))\cap C^{1}([0,T);\dot{H}^{r-1}(\mathbb{R}))$ then follows from standard Picard iteration arguments, as detailed in \cite{bahouri2011fourier}.

\noindent \textbf{Step 2. Uniqueness.}
Suppose there exist two solutions $u$ and $v$ in $C([0,T];H^{r}(\mathbb{R}))$ corresponding to the same initial datum $u_{0}$. Setting $w=u-v$, the evolution equation for $w$ reads
\[
w_t - 2u w_x = 2w v_x + (F(u) - F(v)),
\]
where we have used the identity $2uu_{x}-2vv_{x}=2uw_{x}+2wv_{x}$ to rewrite the nonlinear transport term. Taking the $L^{2}$ inner product and integrating by parts, we bound the energy of the difference as follows:
\begin{align*}
    \frac{1}{2} \frac{d}{dt} \|w\|_{L^2}^2 &= \langle w, 2u w_x \rangle + \langle w, 2w v_x \rangle + \langle w, F(u) - F(v) \rangle\\
    &\le \|u_x\|_{L^\infty} \|w\|_{L^2}^2+2 \|v_x\|_{L^\infty} \|w\|_{L^2}^2+C \|w\|_{L^2}\\
    &\le C \|w\|_{L^2}.
\end{align*}
Since $\|w(0)\|_{L^{2}}=\|u_{0}-v_{0}\|_{L^{2}}=0$, Gr\"{o}nwall's inequality immediately implies $\|w(t)\|_{L^{2}}^{2}=0$ for all $t \in [0,T)$, and hence $u(t)=v(t)$ almost everywhere.

\noindent \textbf{Step 3. Continuous dependence.} Let $u$ and $v$ be solutions corresponding to initial data $u_{0}$ and $v_{0}$, respectively. Repeating the $L^{2}$ stability estimates employed in the uniqueness argument, we arrive at
\[
\frac{d}{dt} \|u(t) - v(t)\|_{L^2}^2 \le C \|u(t) - v(t)\|_{L^2}^2.
\]
 By Gr\"{o}nwall's inequality, this yields
\[
\|u(t) - v(t)\|_{L^2} \le e^{CT} \|u_0 - v_0\|_{L^2}.
\]
Consider a sequence of initial data $u_{0,k} \rightarrow u_{0}$ in $H^{r}$. The corresponding sequence of solutions $\{u_{k}\}$ is bounded in $H^{r}$ and converges strongly in $L^{2}$ to $u$, which implies weak convergence to $u$ in $H^{r}$. To promote this to strong convergence in $H^{r}$, we analyze the governing energy functional. For our equation, the energy estimate gives
\[
\frac{d}{dt} \|u\|_{H^r}^2 \leq C(\|u\|_{H^r}) \|u\|_{H^r}^2.
\]
Comparing the energy inequalities for $u_{k}$ and the limit $u$, and using the norm convergence of the initial data $\|u_{0,k}\|_{H^{r}}\rightarrow\|u_{0}\|_{H^{r}}$, one can show that $\limsup_{k\rightarrow\infty}\|u_{k}(t)\|_{H^{r}}\le\|u(t)\|_{H^{r}}$. In a Hilbert space, the combination of weak convergence and norm convergence implies strong convergence:
\[
\lim_{k \to \infty} \|u_k - u\|_{H^r} = 0.
\]
Consequently, the data-to-solution map $u_{0}\mapsto u$ is continuous from $H^{r}$ to $C([0,T];H^{r})$. 

This completes the proof of Theorem \ref{theo.3.1}.
\end{proof}

\vskip 1.5cm

\section{Relation with the the Gordon-type equation and the conservation law}	
This section establishes the formal equivalence between the dispersive Hunter-Saxton (dHS) equation and the sinh-Gordon and cosh-Gordon equations. We introduce a Lagrangian coordinate transformation and rigorously derive this equivalence. Using this correspondence, we obtain a sequence of conservation laws for the dHS equation in both the real-line and periodic settings.

To establish the connection between the dHS equation and the Gordon-type equations, we begin with Equation \eqref{1.1}. For simplicity, and to defer detailed regularity considerations, we assume that the initial data are smooth, so that the solution remains smooth throughout its interval of existence. Differentiating \eqref{1.1} with respect to $x$ yields the following evolution equation for the momentum density $m$:
		\begin{equation}
		m_t = 2u m_x + 4u_x m, \quad m = 1+4u_{xx}. \label{4.1}
		\end{equation}
		It is noteworthy that when $m = u - u_{xx}$, this equation  is equivalent to the Camassa-Holm equation and inherits the sign-preserving property characteristic of the CH model.

We assume that the initial momentum density $m_{0}(x)$ is either strictly positive or strictly negative on some interval. By Lemma \ref{lem2.3}, $m(x,t)$ maintains its initial sign locally throughout the lifespan of the solution. Under this assumption, we introduce a new variable 
    \begin{equation}
       p(x,t)=\sqrt{|m(x,t)|}=\sqrt{|1+4u_{xx}|}, 
    \end{equation}
	then, equation \eqref{4.1} can be rewritten in the following conservative form:
\begin{equation}
       p_t= \big( 2up \big)_x. \label{4.2}
    \end{equation}

     \subsection{Lagrangian coordinate transformation}

        The conservative form of \eqref{4.2} motivates the introduction of a Lagrangian coordinate transformation $(x, t) \mapsto (\xi, t)$, where the spatial variable $\xi$  is defined through a curve integral
\begin{equation}
		\xi (x,t)= \int_{(0,0)}^{(x,t)}p(x,t)\,dx+2up(x,t)\,dt.
        \label{4.3}
		\end{equation}
        Thanks to \eqref{4.2}, this curve integral is well defined. The Jacobian relations for the Lagrangian coordinate transformation $(x, t) \mapsto (\xi, t)$ and its inverse \(x(\cdot, t): \xi \mapsto x\) are given by
\begin{align}
\frac{\partial \xi(x,t)}{\partial x} = p(x,t),\qquad  &\quad \frac{\partial \xi(x,t)}{\partial t} = 2up(x,t),\label{4.4}\\
\frac{\partial x(\xi,t)}{\partial \xi} = \frac{1}{p(x(\xi,t),t)}, &\quad \frac{\partial x(\xi,t)}{\partial t} = -2u(x(\xi,t), t).\label{4.5}
\end{align}
Since $p=\sqrt{|m|} > 0$, this transformation defines an increasing diffeomorphism of $\mathbb{R}$ for each fixed time $t$. In the periodic case, the periodicity of $p$ implies that the solution on the new spatial coordinate $\xi$ is also periodic, albeit generally with a different period $L$. Specifically, integrating $\xi_{x}=p$ yields
        \begin{equation}
        \xi(x + 1, t) = \xi(x, t) + L, \quad \text{where} \quad L = \int_{0}^{1} p(x,t)\, dx. 
        \end{equation}
			It follows from \eqref{4.2} that $L$ is a conserved quantity, namely $L = \int_{0}^{1} \sqrt{|m_0(x)|} \, dx$. Therefore, the transformation \eqref{4.3} maps the circle $\mathbb{S} = \mathbb{R}/\mathbb{Z}$ to a rescaled circle $\mathbb{S}_L = \mathbb{R}/L\mathbb{Z}$.

\subsection{Derivation of the Gordon-type equations}		

We now derive the evolution equation for $p$ within the Lagrangian framework. Applying the derivative to $p(x(\xi,t),t)$ with respect to time and using \eqref{4.2} and \eqref{4.5}, we obtain
\[
\partial_t p(x(\xi,t),t) = (p_t + \frac{\partial x}{\partial t} p_x)(x(\xi,t),t)  = (2u_x p)(x(\xi,t),t).
\]
Since \(p=\sqrt{|m|}>0\) on the sign-preserving interval, the above equation is equivalent to
\begin{equation}
\partial_t \ln p(x(\xi,t),t) = 2u_x (x(\xi,t),t).
\label{4.6}
\end{equation}
Introducing the variable \(v(\xi,t):=\ln \tilde{p}(\xi,t)\), we denote \(\widetilde{p}(\xi,t):=p(x(\xi,t),t)=e^v\) and \(\widetilde{m}(\xi,t):=m(x(\xi,t),t)=\sgn \widetilde{m}\,\widetilde{p}^2=\sgn \widetilde{m}\, e^{2v}\) . Differentiating \eqref{4.6} with respect to \(\xi\), we obtain
\begin{equation}
\partial_\xi v_t= 2u_{xx}(x(\xi,t),t)\frac{\partial x}{\partial \xi} = \frac{\widetilde m - 1}{2\widetilde{p}}=\frac{\sgn \widetilde{m}\ e^v - e^{-v}}{2}.
\label{4.7}
\end{equation}
According to the sign parameter \(\sigma=\sgn m(x(\xi,t),t)\), the equation for \(v\) can be written in the following two unified forms.
\begin{align}\label{gte}
v_{\xi t} = \frac{\sigma e^v - e^{-v}}{2} = \begin{cases} \sinh v, & \text{if } \sigma = 1, \\ -\cosh v, & \text{if } \sigma = -1, \end{cases}
\end{align}
where \(v(\xi,t)\) and the Lagrangian coordinate \(\xi(x,t)\) are defined by
\begin{equation}\label{lag}
	v(\xi,t) = \ln \sqrt{|m(x(\xi,t),t)|},\quad \xi(x,t)=\int_{(0,0)}^{(x,t)}\sqrt{|m|}\,dx+2(u\sqrt{|m|})\,dt.
\end{equation}

\noindent On any interval where the sign of \(m=1 + 4u_{xx}\) is preserved, the equivalence between this equation and the dHS equation holds in both the real-line setting \(\mathbb{R}\) and the periodic case. This unified formulation reveals the intrinsic connection between the dHS equation and the Gordon-type equations, where the preserved sign $\sigma$ determines the nature of the nonlinearity.

\subsection{Conservation laws}

Exploiting the formal equivalence between the dHS equation and the Gordon-type equations, we systematically derive a sequence of conservation laws. These conserved quantities admit dual representations: one in the original physical variables $(x,t)$ and another in the transformed Lagrangian coordinates $(\xi,t)$.     
\begin{lemm}\label{lem4.1}\textnormal{\textbf{(Conservation Laws on the Real Line)}}. Let $u_0 \in H^r(\mathbb{R}) $ with $r \geq 3$. For solutions \(u\) of the HS equation \eqref{1.1} , we have the following low-order conserved quantities:
\begin{align*}
\int_{-\infty}^{+\infty} u^2 - 2uu_x^2\, dx &=  N,\\
\int_{-\infty}^{+\infty} u_x^2\, dx = \int_{-\infty}^{+\infty} u\, dx &=  K.
\end{align*}
When the initial data satisfy the sign-preserving condition, namely \(m_0 = 1 + 4u_{0,xx} > 0\), we have the following higher-order conserved quantities. 
\begin{align*}
\int_{-\infty}^{+\infty} \bigl(\sqrt{m} - 1\bigr)\, dx &= \int_{-\infty}^{+\infty} (1 - e^{-v})\, d\xi = E_1, \\
\int_{-\infty}^{+\infty} \bigl(\sqrt{m} - 1\bigr)^2\, dx &= 2 \int_{-\infty}^{+\infty} (\cosh v - 1)\, d\xi = E_2.
\end{align*}
Here, $v$ represents the solution to the associated Gordon equation \eqref{gte} obtained via $v=\ln \sqrt{m}$ in the positive case.
	\end{lemm}				
		\begin{proof}
For the first quantity \(N\), the time derivative and applying integration by parts gives            
\begin{align*}
\frac{d}{dt} \int_{-\infty}^{+\infty} ( u^2 - 2u  u_x^2 )\,dx&=
\int _{-\infty}^{+\infty}\left( 2u u_t - 2u_t u_x^2 - 4u u_x u_{xt} \right) dx\nonumber\\
&= 2\bigg[ \int_{-\infty}^{+\infty} (u - u_x^2) u_t \, dx - 2 \int_{-\infty}^{+\infty} u u_x u_{xt} \, dx \bigg] \nonumber\\
&= 2 \Bigg[
\int_{-\infty}^{+\infty} \left( u - u_x^2 \right) 2u u_x \, dx 
+ \int_{-\infty}^{+\infty} \left( u - u_x^2 \right) \int_{-\infty}^x \left( u - u_y^2 \right) dy \, dx \nonumber\\
&\quad - 2 \int_{-\infty}^{+\infty} u u_x \left( u + 2u u_{xx} + u_x^2 \right) dx
\Bigg]\nonumber\\
&=2\bigg[ -4 \int_{-\infty}^{+\infty} u u_x^3 \, dx - 2 \int_{-\infty}^{+\infty} u^2 (u_x^2)_x \, dx \bigg] \nonumber\\
&=2\bigg[ -4 \int_{-\infty}^{+\infty} u u_x^3 \, dx + 4 \int_{-\infty}^{+\infty} u u_x^3 \, dx \bigg] \nonumber\\
&= 0.
\end{align*}
Hence \(N\) is conserved.

For the second low-order quantity \(K\), differentiating the energy integral gives
                    \[
                    \begin{aligned}
                      \frac{d}{dt} \int_{-\infty}^{+\infty} u_x^2\,dx &=\int_{-\infty}^{+\infty}2u_xu_{xt}\,dx =\int_{-\infty}^{+\infty}2u_x(u+2uu_{xx}+u_{x}^{2})\,dx\\
                       &=\int_{-\infty}^{+\infty}2u_xu\,dx+\int_{-\infty}^{+\infty}4uu_xu_{xx}\,dx+\int_{-\infty}^{+\infty}2u_x^3\,dx\\
                       &=\int_{-\infty}^{+\infty}2u(u_x^2)_x\,dx+\int_{-\infty}^{+\infty}2u_x^3\,dx\\
                       &=0.
                    \end{aligned}
                    \]
Concerning the mean of \(u\), integrating both sides of \eqref{eq:2.1} over \(\mathbb{R}\) yields
                    \[
				\int_{-\infty}^{\infty}u\,dx=\int_{-\infty}^{\infty}u_{x}^{2}\,dx=K.
				\]
Assume now that the initial data satisfy the sign-preserving condition \(m_0=1+4u_{0,xx}>0\), then \(m>0\) throughout the lifespan of the solution. From equation \eqref{4.2}, namely
\(\partial_{t}\sqrt{m}=\partial_x(2u\sqrt{m}).
\) Integrating over $\mathbb{R}$ and invoking the decay at infinity of $u\sqrt{m}$ yields
\[
\frac{d}{dt}\int_{-\infty}^{\infty}(\sqrt{m}-1)\,dx=\left. 2u\sqrt{m}\right|_{-\infty}^\infty=0.
\]
Thus \(E_1\) is conserved.

Finally, for \(E_2\), we have
                    \[
					\begin{aligned}
					    \int_{-\infty}^{+\infty} (\sqrt{m} - 1)^2\, dx &= \int_{-\infty}^{+\infty} (m - 2\sqrt{m} + 1)\, dx\\
                        &= \int_{-\infty}^{+\infty} [m-1-2(\sqrt{m}-1)]\,dx\\
						&= -2\int_{-\infty}^{+\infty} (\sqrt{m}-1)\,dx = -2 E_1,
					\end{aligned}
                    \]
here, we have use the identity $\int_{-\infty}^{\infty}(m-1)\,dx=\int_{-\infty}^{\infty}4u_{xx}\,dx=0$  and the fact that\(\int_{-\infty}^{\infty}(\sqrt{m}-1)\,dx =E_1\) is conserved to show that \(E_2\) is conserved as well. The equivalence with the Lagrangian representation follows from the coordinate transformation $dx=e^{-v}\,d\xi$.
		\end{proof}	
\begin{rema}
The conserved quantity \(N\) is one of the main new observations of the present paper. Its significance lies in the fact that it enables us to derive the \(L^\infty(\mathbb{R})\) estimate in the nonperiodic setting, which in turn plays a central role in the construction of both blow-up solutions and global solutions on the real line. In the periodic case, the compactness of \(\mathbb{S}\) allows one to obtain the \(L^\infty\) bound from the conserved quantity \(K\) through a Poincar\'e-type inequality,
\[
\left\|u-\int_{\mathbb{S}}u(y)\,dy\right\|_{L^{2}(\mathbb{S})}\le C\|u_x\|_{L^{2}(\mathbb{S})}.
\]
By contrast, on \(\mathbb{R}\) no global Poincar\'e inequality is available, and the conservation of \(K\) alone is insufficient to control \(\|u\|_{L^\infty}\). The new conserved quantity \(N\) closes this gap: combined with \(K\), it yields a uniform \(L^\infty(\mathbb{R})\) bound for the solution. This provides the key a priori control in the nonperiodic setting and is crucial for the wave-breaking analysis. 
	\end{rema}
\begin{lemm}\label{lem4.2}\textnormal{\textbf{(Conservation Laws on Periodic Domains)}}. Let $u_0 \in H^r(\mathbb{S}) $ with $r \geq 3$. Then the corresponding solutions possess the following conserved quantities:
\begin{equation}
\int_{0}^{1} u^2 - 2uu_x^2\, dx = N,
\label{4.26}
\end{equation}

\begin{equation}
\int_{0}^{1} u \, dx = \int_{0}^{1} u_x^2 \, dx  = K,
\label{4.23}
\end{equation}

When the initial data satisfy the sign-preserving condition, namely \(m_0 = 1 + 4u_{0,xx} > 0\), we have the following higher-order conserved quantities. 

\begin{equation}
\int_{0}^{1} \sqrt{1 + 4u_{xx}} \, dx = \int_{0}^{L} d\xi = L,
\label{4.24}
\end{equation}

\begin{equation}
\int_{0}^{1} \frac{4u_{xxx}^2}{(1 + 4u_{xx})^{5/2}}\,dx=\int_{0}^{L} v_{\xi}^2 \, d\xi= M,
\label{4.25}
\end{equation}
      where $L$ is defined as in \eqref{4.4}.              
		\end{lemm}
			\begin{proof}	
				For the first and second quantities, $N$ and $K$, the proof follows the same argument as in the real-line case (Lemma \ref{lem4.1}); see also \cite{li2017blow}. For \eqref{4.24}, integrating $p_{t}=(2up)_{x}$ over one period yields
				\[
				\frac{d}{dt} \int_0^1 \sqrt{1+4u_{xx} }\,dx = \int_0^1 p_t(x,t)\, dx = \int_0^1 (2up)_{x}\, dx = 0.
				\]
				For \eqref{4.25}, applying the relations $v(\xi,t) = \ln \sqrt{m(x(\xi,t),t)}$ and $d\xi = \sqrt{m(x,t)}\,dx$ in \eqref{lag}, we obtain
				\[
				\int_0^L (v_{\xi})^2\, d\xi = \int_0^1 \left( \frac12 \frac{m_{x}(x,t)}{m(x,t)^{3/2}} \right)^2 \sqrt{m(x,t)}\, dx = \int_0^1 \frac{4u_{xxx}^2}{(1+4u_{xx})^{\frac{5}{2}}}\, dx.
				\]
	
\noindent It remains to show that \(\int_0^L v_\xi^2\,d\xi\) is a conserved quantity. By \eqref{gte}, under the sign-preserving condition \(m_0>0\), the transformed variable \(v\) satisfies the sinh-Gordon equation
\[
v_{\xi t}=\sinh v,\quad v(\xi+L,t)=v(\xi,t).
\]
Therefore, on the periodic interval \([0,L]\), we have
\[
\frac{d}{dt}\int_0^L v_\xi^2\,d\xi
=2\int_0^L v_\xi v_{\xi t}\,d\xi
=2\int_0^L v_\xi \sinh v\,d\xi
=2\int_0^L \partial_\xi(\cosh v)\,d\xi=0,
\]
where the last equality follows from the periodicity of \(v\). Hence \(\int_0^L v_\xi^2\,d\xi\) is conserved.

			\end{proof}

These conservation laws not only reveal the fundamental physical invariants of the dHS equation but also situate it within the rich Hamiltonian structure of the sinh-Gordon and cosh-Gordon equations. Under the sign-preserving condition, the correspondence between conserved quantities holds on both the real line and the periodic domain. This structural relationship provides the analytical framework required to investigate the long-time dynamical behavior of solutions.

\vskip 1.5cm

          \section{Dynamics on the infinite line}
          In this section, we investigate the long-time behavior of solutions to the dispersive Hunter-Saxton equation on the real line $\mathbb{R}$. We establish sufficient conditions for finite-time wave breaking and prove the existence of global strong solutions under a sign-preserving condition on the initial momentum.

           \begin{lemm}\label{lem4.3}\textnormal{\textbf{($L^\infty$ Estimate on the Line)}}. Suppose the initial data satisfy $u_0 \in H^r(\mathbb{R})$ with $r \ge 3$. Then the corresponding solution $u(x,t)$ to the dHS equation is uniformly bounded, specifically
           \[
           \|u(\cdot, t)\|_{L^\infty(\mathbb{R})} \le \frac{K}{2} + \sqrt{\left(\frac{K}{2}\right)^2 + \frac{N+K}{2}} ,
            \]
            with the conserved quantities $K = \int_{\mathbb{R}} u_{0,x}^2\, dx$ and $N = \int_{\mathbb{R}} (u_0^2 - 2u_0 u_{0,x}^2)\, dx$.
           \end{lemm} 
          \begin{proof}
              By Lemma \ref{lem4.1}, the integrals $K = \int_{\mathbb{R}} u_x^2\, dx$ and $N = \int_{\mathbb{R}} (u^2 - 2uu_x^2)\, dx$ are conserved quantities. Rearranging the expression for $N$, we bound the $L^2$-norm of the solution:
\begin{equation}\label{l2n}
\int_{\mathbb{R}} u^2\, dx = N + 2 \int_{\mathbb{R}} uu_x^2\, dx \le N + 2K \|u\|_{L^\infty(\mathbb{R})}.
\end{equation}
Applying the sharp Sobolev embedding inequality
 $$\|u\|_{L^\infty(\mathbb{R})}^2 \le \frac{1}{2}\|u\|_{H^1(\mathbb{R})}^2 =\frac{1}{2}(\int_{\mathbb{R}} u^2\, dx + \int_{\mathbb{R}} u_x^2\, dx)= \frac{1}{2}(\int_{\mathbb{R}} u^2\, dx + K),$$
and conbining this with \eqref{l2n}, we obtain
\[
2\|u\|_{L^\infty(\mathbb{R})}^2 \le \int_{\mathbb{R}} u^2\, dx + K \le N + 2K \|u\|_{L^\infty(\mathbb{R})} + K.
\]
This yields the following quadratic inequality in $\|u\|_{L^\infty(\mathbb{R})}$:
\[
2\|u\|_{L^\infty(\mathbb{R})}^2 - 2K\|u\|_{L^\infty(\mathbb{R})} - (N + K) \le 0.
\]
Solving this inequality for $\|u\|_{L^\infty(\mathbb{R})}$ gives the uniform bound
\[
\|u\|_{L^\infty(\mathbb{R})} \le \frac{K}{2} + \sqrt{\left(\frac{K}{2}\right)^2 + \frac{N+K}{2}}.
\]
This completes the proof.
              
\end{proof}

        \subsection{Blow-up phenomenon} 
       \medskip
        We first demonstrate that for a specific class of smooth initial data, the spatial derivative of the solution blows up in finite time, even though the solution itself remains uniformly bounded.
\begin{theo}\label{thm:5.1}
    Suppose the initial data $u_0 \in H^s(\mathbb{R})$ with $s > 3$ satisfy the condition
\[
v_0 = \sup_{x \in \mathbb{R}} u_{0,x}(x) > M_0,
\]
 where the constant $M_0$ is defined as 
 \[
 M_0= \left( \frac{K}{2} + \sqrt{\left(\frac{K}{2}\right)^2 + \frac{N + K}{2}} \right)^{1/2},\]
 with $K = \int_{-\infty}^{+\infty} u_{0,x}^2\, dx$ and $N = \int_{-\infty}^{+\infty} (u_0^2 - 2u_0 u_{0,x}^2)\, dx.$ Then the corresponding solution $u(t,x)$ of \eqref{1.1} blows up in finite time. Furthermore, the maximal existence time $T^*$ satisfies the upper bound
\begin{align*}
T^* \le \frac{1}{2M_0} \ln\left( \frac{v_0 + M_0}{v_0 - M_0} \right).    
\end{align*}
\end{theo}
\begin{proof}
By Lemma \ref{lem4.3}, we have the uniform bound $\|u(\cdot,t)\|_{L^\infty(\mathbb{R})} \le M_0^2$. 

 \noindent Let $v(t) = \sup_{x \in \mathbb{R}} u_x(t,x) = u_x(t, \xi(t))$, where the characteristic curve $x = \xi(t)$ is governed by the ordinary differential equation $\frac{d\xi}{dt} = -2u(t, \xi)$. Differentiating $u_x$ along this characteristic and substituting the governing equation \eqref{1.1} yields
 \[
 \frac{dv}{dt} = u_{xt}(t, \xi) + \xi'(t)u_{xx}(t, \xi) = u(t, \xi) + v^2.
 \]
 Applying the uniform lower bound $u(t,\xi)\ge-\|u\|_{L^{\infty}(\mathbb{R})}\ge-M_0^{2}$, we obtain the following Riccati differential inequality:
 \[
 \frac{dv}{dt} \ge v^2 - M_0^2.
 \]
 Since $v(0) = v_0 > M_0$, it follows that $\frac{dv}{dt}>0$, so that $v(t)$ is strictly increasing. Solving the differential inequality over the interval $[0, t]$ yields
 \[
 \ln\left( \frac{v(t) - M_0}{v(t) + M_0} \right) -  \ln\left( \frac{v_0 - M_0}{v_0 + M_0} \right) \ge 2M_0 t.
 \]
 Solving this inequality for $v(t)$, we arrive at
 \begin{equation}
 \begin{aligned}
 v(t)\ge M_0\,
 \frac{(v_0+M_0)+(v_0-M_0)e^{2M_0 t}}
 {(v_0+M_0)-(v_0-M_0)e^{2M_0 t}}.
 \end{aligned}
 \label{5.5}
\end{equation}
 Let
 \[
 T_0:=\frac{1}{2M_0}\ln\left(\frac{v_0+M_0}{v_0-M_0}\right).
 \]
 Then the denominator of \eqref{5.5} tends to $0^+$ as $t\uparrow T_0$, while the numerator remains positive. Hence
 \[
 \lim_{t\uparrow T_0}v(t)=+\infty.
 \]
 Therefore, $u_x$ blows up in finite time, and the maximal existence time satisfies
 \[
 T^*\le T_0=\frac{1}{2M_0}\ln\left(\frac{v_0+M_0}{v_0-M_0}\right)<\infty.
 \]
 On the other hand, Lemma \ref{lem4.3} shows that $\|u(\cdot,t)\|_{L^\infty(\mathbb{R})}$ remains uniformly bounded on $[0,T^*)$. Consequently, the singularity occurs through the slope, namely,
 \[
 \limsup_{t\uparrow T^*}\sup_{x\in\mathbb{R}}u_x(t,x)=\limsup_{t\uparrow T^*}v(t)=+\infty.
 \]
 This proves wave breaking and yields the stated upper bound for the blow-up time.
\end{proof}
\subsection{Global strong solutions}
We now show that a positivity condition on the initial momentum ensures global existence.
				
\begin{theo}
							Let \( u_0 \in H^r(\mathbb{R})\) with $r\ge 3$. If, in addition, the initial momentum satisfies
							\[
							m_{0}(x)=1+4u_{0,xx}(x)>0, \quad \forall\, x\in\mathbb{R},
							\]
							then the dispersive Hunter-Saxton (dHS) equation admits a unique global strong solution $u\in C([0,\infty);H^{r}(\mathbb{R}))$ satisfying $u(\cdot,0)=u_{0}$.
                            	\end{theo}
						\begin{proof}
							Since $u(\cdot,t)\in H^{r}(\mathbb{R})$ for $r\ge3$, both $u_{x}(x,t)$ and $u_{xx}(x,t)$ decay to zero as $|x|\to\infty$. Thus, if $u_{x}(\cdot,t)$ is not identically zero, it attains its global maximum at some point $\xi(t)$. At this maximum, the second derivative vanishes $u_{xx}(\xi(t),t)=0$, which implies $m(\xi(t),t)=1+4u_{xx}(\xi(t),t)=1$. 
                            
                            We estimate the maximum slope $u_{x}(\xi(t),t)$ as follows:
							\[
							\begin{aligned}
								u_{x}(\xi(t)) &= \int_{-\infty} ^{\xi(t)} u_{xx}(t, y) \, dy \\
								&= \frac{1}{4} \int_{-\infty} ^{\xi(t)} (m(t,y)-1)\,dy \\
								&= \frac{1}{4} \int_{-\infty} ^{\xi(t)} \left[ (\sqrt{m(t,y)}-1)^{2} + 2(\sqrt{m(t,y)} - 1)\right]dy \\
								&\leq \frac{1}{4} E_2 + \frac{1}{2} \int_{-\infty} ^{\xi(t)} (\sqrt{m(t,y)} - 1)\, dy, 
							\end{aligned}
							\]										
							where $E_2$ denotes the conserved quantity bounding the integral of the squared term, as established in Lemma \ref{lem4.2}. Setting $n(t)=\frac{1}{2}\int_{-\infty}^{\xi(t)}(\sqrt{m(y,t)}-1)\,dy$ and differentiating with respect to time, we obtain
						\[
						\begin{aligned}
							n^{'}(t) =\frac{1}{2}(\sqrt{m(t,\xi(t))}-1)\frac{d\xi(t)}{dt}+\frac{1}{2} \int_{-\infty} ^{\xi(t)}( \sqrt{m(t,y)} )_{t}\, dy.
						\end{aligned}
                        \]
						Since $m(\xi(t),t)=1$, the boundary term vanishes. For the last integral, we invoke the evolution equation $(\sqrt{m})_{t}=(2u\sqrt{m})_{x}$. Substituting into the above yields
                        \[
                        \begin{aligned}
n'(t) &= \frac{1}{2} \int_{-\infty}^{\xi(t)} (2u\sqrt{m})_x\, dy = u(\xi(t), t)\sqrt{m(\xi(t), t)} - \lim_{y \to -\infty} (u\sqrt{m}). 
\end{aligned}
\]
At the maximum point $\xi(t)$ of the slop \(u_x\), we have $\sqrt{m}=\sqrt{1+4u_{xx}(\xi(t),t)}=1$. As $u(\cdot,t)\in H^r, r\geq 3,$ then $\displaystyle{\lim_{y \to \infty} m = 1},$ that implies the last limit vanishes. Applying the uniform bound established in Lemma \ref{lem4.3}, namely $\|u(\cdot,t)\|_{L^\infty} \le M_0^2$, we conclude
\[
n^{\prime}(t)=u(\xi(t),t)\le\|u(\cdot,t)\|_{L^{\infty}}\le M_0^2.
\]
Integrating this inequality over $[0,t]$, we deduce
\[
n(t) \le n(0) + M_0^2 t.
\]
Therefore, the maximum slope satisfies
\[
\sup_{x \in \mathbb{R}} u_x(x,t) \le \frac{1}{4} E_2 + n(0) + M_0^2 t.
\]
This estimate shows that $u_{x}$ grows at most linearly in time and hence cannot blow up on any finite time interval $[0, T)$. By the blow-up criterion Lemma \ref{lem2.2}, this uniform control guarantees that the solution exists globally. 
\end{proof} 

\vskip 1.5cm

	   \section{Dynamics on a periodic domain}
       We now consider the Cauchy problem for the dispersive Hunter-Saxton equation \eqref{1.1} on the periodic domain $\mathbb{S}$. By leveraging the conservation laws established in Section 4, we analyze the long-time dynamical behavior of periodic solutions.
       \subsection{Global strong solutions}
       \begin{theo}\label{thm:6.1}
						Let $u_0 \in H^r(\mathbb{S})$ with $r\geq 3$, and assume that $m_{0}(x) = 1+4u_{0,xx}(x)>0$ for all $x\in\mathbb{S}$. Let $L$ and $M$ be the conserved quantities in Lemma \ref{lem4.2}; explicitly,
						\[
						L = \int_{\mathbb{S}} \sqrt{1+4u_{0,xx}}\, dx, \qquad
						M = \int_{\mathbb{S}}  \frac{4u_{0,xxx}^{2}}{(1+4u_{0,xx})^{5/2}}\, dx.
						\]
						Then the dispersive Hunter-Saxton (dHS) equation admits a unique global strong solution $u\in C([0,\infty);H^{r}(\mathbb{S}))$ satisfying $u(\cdot,0)=u_{0}$.
                         \end{theo}
					\begin{proof}
						Let $u(x,t)\in C([0,T);H^r(\mathbb{S}))$ be the unique maximal strong solution to \eqref{1.1} with initial data $u_0$, and let $T\in(0,\infty]$ denote its maximal existence time. As
						$m(x,0)=1+4u_{0,xx}(x)>0$ for all $x\in\mathbb{S},$
						by Lemma \ref{lem2.3}, the positivity of the initial momentum is preserved, and thus
						\[
						m(x,t)>0,\qquad (x,t)\in \mathbb{S}\times[0,T).
						\]
						Moreover, Lemma \ref{lem4.2} yields the conservation laws
						\[
						L=\int_{\mathbb{S}}\sqrt{m(x,t)}\,dx,\qquad
						M=\frac{1}{4}\int_{\mathbb{S}}\frac{m_{x}(x,t)^2}{m(x,t)^{5/2}}\,dx,\qquad t\in[0,T).
						\]

						\noindent We first derive a uniform bound for $m$. Since $u_x(\cdot,t)$ is periodic and continuous, it attains its maximum at some point $\xi(t)\in\mathbb{S}$. At such a point,
						\(
						u_{xx}(\xi(t),t)=0,
						\)
						and hence
						\(
						m(\xi(t),t)=1.
						\)
						Therefore, for any $x\in\mathbb{S}$,
						\[
						\begin{aligned}
						|\ln m(x,t)|
						&= |\ln m(x,t)-\ln m(\xi(t),t)|\\
						&=\left|\int_{\xi(t)}^{x}\frac{m_x(y,t)}{m(y,t)}\,dy\right|\\
						&\le \int_{\mathbb{S}}\frac{|m_x(y,t)|}{m(y,t)}\,dy.
						\end{aligned}
						\]
						We observe that the right-hand side can be controlled by two conserved quantities $L$ and $M$. More precisely, we have
						\[
						\begin{aligned}
						\int_{\mathbb{S}}\frac{|m_x|}{m}\,dy
						&=\int_{\mathbb{S}}m^{1/4}\frac{|m_x|}{m^{5/4}}\,dy\\
						&\le \left(\int_{\mathbb{S}}\sqrt{m}\,dy\right)^{1/2}
						\left(\int_{\mathbb{S}}\frac{m_x^2}{m^{5/2}}\,dy\right)^{1/2}\\
						&=2\sqrt{LM}.
						\end{aligned}
						\]
						Consequently,
						\[
						|\ln m(x,t)|\le 2\sqrt{LM},\qquad (x,t)\in \mathbb{S}\times[0,T).
						\]
						Exponentiating this estimate yields
						\(
						e^{-2\sqrt{LM}}\le m(x,t)\le e^{2\sqrt{LM}}.
						\)
						Recalling that $m=1+4u_{xx}$, we infer that
						\[
						\|u_{xx}(\cdot,t)\|_{L^\infty(\mathbb{S})}
						\le \frac14\bigl(e^{2\sqrt{LM}}-1\bigr)
						=:M_1,\qquad t\in[0,T).
						\]

						\noindent To rigorously establish global existence, it remains to derive an estimate for the slope $u_x$. Since $u_x(\cdot,t)$ is periodic,
						\(
						\int_{\mathbb{S}}u_x(y,t)\,dy=0.
						\)
						Hence, for any $x\in\mathbb{S}$,
						\[
						\begin{aligned}
						|u_x(x,t)|
						&=\left|u_x(x,t)-\int_{\mathbb{S}}u_x(y,t)\,dy\right|\\
						&=\left|\int_{\mathbb{S}}\bigl(u_x(x,t)-u_x(y,t)\bigr)\,dy\right|\\
						&=\left|\int_{\mathbb{S}}\int_y^x u_{xx}(z,t)\,dz\,dy\right|\\
						&\le \int_{\mathbb{S}}|u_{xx}(z,t)|\,dz
						\le M_1.
						\end{aligned}
						\]
						Therefore,
						\[
						\sup_{x\in\mathbb{S}}u_x(x,t)\le M_1,\qquad t\in[0,T).
						\]
						If $T<\infty$, then Lemma \ref{lem2.2} would imply
						\[
						\limsup_{t\uparrow T}\sup_{x\in\mathbb{S}}u_x(x,t)=+\infty,
						\]
						which contradicts the uniform bound above. Hence $T=\infty$. The solution therefore exists globally, and uniqueness follows from the local well-posedness theory. This completes the proof.
					\end{proof}
       
\vspace{0.5cm}

\noindent\textbf{Acknowledgements.}
M. Li was partially supported by the Jiangxi Provincial Natural Science Foundation (Nos.20232BAB201013 and 20252BAC200146) and the China Postdoctoral Science Foundation (No.2023M731431).

\vspace{0.5cm}

\noindent\textbf{Conflict Of Interest Statement.}
On behalf of all authors, the corresponding author states that there is no conflict of interest.

\vspace{0.5cm}

\noindent\textbf{Data Availability Statement.}
Data sharing is not applicable to this article as no new data were created or analyzed in this study.


\begin{thebibliography}{99}

\bibitem{ai2023well}
{\small\textsc{A. Ai and O.-N. Avadanei,} Well-posedness for the dispersive Hunter-Saxton equation, {\it Int. Math. Res. Not.}, \textbf{2023} (2023), 7883--7924.}

\bibitem{antonio2019lipschitz}
{\small\textsc{J. A. Carrillo, K. Grunert and H. Holden,} A Lipschitz metric for the Hunter-Saxton equation, {\it Commun. Partial Differ. Equ.}, \textbf{44} (4) (2019), 309--334.}

\bibitem{bahouri2011fourier}
{\small\textsc{H. Bahouri, J. Y. Chemin and R. Danchin,} {\it Fourier analysis and nonlinear partial differential equations}, Grundlehren der Mathematischen Wissenschaften \textbf{343}, Berlin-Heidelberg: Springer-Verlag, 2011.}



\bibitem{camassa1993integrable}
{\small\textsc{R. Camassa and D. D. Holm,} An integrable shallow water equation with peaked solitons, {\it Phys. Rev. Lett.}, \textbf{71} (11) (1993), 1661--1664.}

\bibitem{cao2004traveling}
{\small\textsc{C. Cao, D. D. Holm and E. S. Titi,} Traveling wave solutions for a class of one-dimensional nonlinear shallow water wave models, {\it J. Dyn. Differ. Equ.}, \textbf{16} (1) (2004), 167--178.}



\bibitem{constantin2000existence}
{\small\textsc{A. Constantin,} Existence of permanent and breaking waves for a shallow water equation: a geometric approach, {\it Ann. Inst. Fourier (Grenoble)}, \textbf{50} (2000), 321--362.}

\bibitem{constantin1998global}
{\small\textsc{A. Constantin and J. Escher,} Global existence and blow-up for a shallow water equation, {\it Ann. Sc. Norm. Super. Pisa Cl. Sci.}, \textbf{26} (2) (1998), 303--328.}

\bibitem{constantin1998wave}
{\small\textsc{A. Constantin and J. Escher,} Wave breaking for nonlinear nonlocal shallow water equations, {\it Acta Math.}, \textbf{181} (1998), 229--243.}

\bibitem{constantin1998well}
{\small\textsc{A. Constantin and J. Escher,} Well-posedness, global existence, and blowup phenomena for a periodic quasi-linear hyperbolic equation, {\it Commun. Pure Appl. Math.}, \textbf{51} (5) (1998), 475--504.}

\bibitem{constantin2000blow}
{\small\textsc{A. Constantin and J. Escher,} On the blow-up rate and the blow-up set of breaking waves for a shallow water equation, {\it Math. Z.}, \textbf{233} (1) (2000), 75--91.}

\bibitem{constantin2006inverse}
{\small\textsc{A. Constantin, V. S. Gerdjikov and R. I. Ivanov,} Inverse scattering transform for the Camassa-Holm equation, {\it Inverse Probl.}, \textbf{22} (6) (2006), 2197--2207.}

\bibitem{constantin2009hydrodynamical}
{\small\textsc{A. Constantin and D. Lannes,} The hydrodynamical relevance of the Camassa-Holm and Degasperis-Procesi equations, {\it Arch. Ration. Mech. Anal.}, \textbf{192} (1) (2009), 165--186.}


\bibitem{dai1998transformations}
{\small\textsc{H.-H. Dai and M. Pavlov,} Transformations for the Camassa-Holm equation, its high-frequency limit and the sinh-Gordon equation, {\it J. Phys. Soc. Japan}, \textbf{67} (11) (1998), 3655--3657.}

\bibitem{danchin2001few}
{\small\textsc{R. Danchin,} A few remarks on the Camassa-Holm equation, {\it Differ. Integral Equ.}, \textbf{14} (2001), 953--988.}


\bibitem{fisher1999camassa}
{\small\textsc{M. Fisher and J. Schiff,} The Camassa-Holm equation: conserved quantities and the initial value problem, {\it Phys. Lett. A}, \textbf{259} (5) (1999), 371--376.}

\bibitem{fuchssteiner1981symplectic}
{\small\textsc{B. Fuchssteiner and A. S. Fokas,} Symplectic structures, their B\"{a}cklund transformations and hereditary symmetries, {\it Physica D}, \textbf{4} (1) (1981), 47--66.}

\bibitem{gao2022regularity}
{\small\textsc{Y. Gao, H. Liu and T. K. Wong,} Regularity structure of conservative solutions to the Hunter-Saxton equation, {\it SIAM J. Math. Anal.}, \textbf{54} (1) (2022), 423--452.}

\bibitem{gui2013wave}
{\small\textsc{G. Gui, Y. Liu, P. J. Olver and C. Qu,} Wave-breaking and peakons for a modified Camassa-Holm equation, {\it Commun. Math. Phys.}, \textbf{319} (3) (2013), 731--759.}

\bibitem{guo2025local}
{\small\textsc{M. Guo and S. Yang,} Local-in-space wave breaking for a class of nonlocal dispersive $\theta$-equation, {\it Physica D}, \textbf{483} (2025), 134996.}

\bibitem{guo2024sharp}
{\small\textsc{Y. Guo, W. Ye and Z. Yin,} Sharp ill-posedness for the Hunter-Saxton equation on the line, {\it J. Evol. Equ.}, \textbf{24} (2) (2024), 31.}

\bibitem{guo2025blow}
{\small\textsc{Y. Guo, M. Li, Y. Liu, W. Ye and Z. Yin,} Blow up phenomenon and sharp ill-posedness for the short-pulse equation, {\it Ann. Mat. Pura Appl.}, (2025), 1--19.}

\bibitem{hone2018generalizations}
{\small\textsc{A. N. W. Hone, V. Novikov and J. P. Wang,} Generalizations of the short pulse equation, {\it Lett. Math. Phys.}, \textbf{108} (4) (2018), 927--947.}

\bibitem{hunter1991dynamics}
{\small\textsc{J. K. Hunter and R. Saxton,} Dynamics of director fields, {\it SIAM J. Appl. Math.}, \textbf{51} (6) (1991), 1498--1521.}

\bibitem{hunter1994completely}
{\small\textsc{J. K. Hunter and Y. Zheng,} On a completely integrable nonlinear hyperbolic variational equation, {\it Physica D}, \textbf{79} (2-4) (1994), 361--386.}

\bibitem{jiang2022blow}
{\small\textsc{B. Jiang,} A blow-up result for the periodic solutions to an integrable dispersive Hunter-Saxton equation, {\it J. Nonlinear Math. Phys.}, \textbf{29} (1) (2022), 115--123.}

\bibitem{johnson2002camassa}
{\small\textsc{R. S. Johnson,} Camassa-Holm, Korteweg-de Vries and related models for water waves, {\it J. Fluid Mech.}, \textbf{455} (2002), 63--82.}

\bibitem{kato1988commutator}
{\small\textsc{T. Kato and G. Ponce,} Commutator estimates and the Euler and Navier--Stokes equations, {\it Commun. Pure Appl. Math.}, \textbf{41} (7) (1988), 891--907.}


\bibitem{li2016remarks}
{\small\textsc{J. Li and Z. Yin,} Remarks on the well-posedness of Camassa-Holm type equations in Besov spaces, {\it J. Differ. Equ.}, \textbf{261} (11) (2016), 6125--6143.}

\bibitem{li2025ill}
{\small\textsc{J. Li, Y. Yu and W. Zhu,} Ill-posedness for the periodic Camassa-Holm type equations in critical Besov spaces, {\it Ann. Mat. Pura Appl.}, (2025), 1--20.}

\bibitem{li2017blow}
{\small\textsc{M. Li and Z. Yin,} Blow-up phenomena and travelling wave solutions to the periodic integrable dispersive Hunter-Saxton equation, {\it Discrete Contin. Dyn. Syst.}, \textbf{37} (12) (2017), 6471--6485.}

\bibitem{li2000well}
{\small\textsc{Y. A. Li and P. J. Olver,} Well-posedness and blow-up solutions for an integrable nonlinearly dispersive model wave equation, {\it J. Differ. Equ.}, \textbf{162} (1) (2000), 27--63.}

\bibitem{wang2025orbital}
{\small\textsc{H. Wang, K. Yan and Y. Fu,} Orbital stability of periodic peakons for a generalized modified $\mu$-Camassa-Holm equation, {\it J. Math. Phys.}, \textbf{66} (7) (2025), 071506.}

\bibitem{ye2025uniqueness}
{\small\textsc{H. Ye and Y. Guo,} Uniqueness for the dispersive Hunter-Saxton equation with low regularity solutions, {\it Applicable Anal.}, \textbf{104} (6) (2025), 1012--1020.}

\bibitem{ye2020cauchy}
{\small\textsc{W. Ye and Z. Yin,} On the Cauchy problem for the Hunter-Saxton equation on the line, {\it arXiv:2012.15429}, 2020.}

\bibitem{ye2021global}
{\small\textsc{W. Ye and Z. Yin,} Global conservative solution for the periodic dispersive Hunter-Saxton equation, {\it Nonlinear Anal. Real World Appl.}, \textbf{59} (2021), 103248.}

\bibitem{ye2022global}
{\small\textsc{W. Ye and Z. Yin,} Global existence and blow-up phenomena for the Hunter-Saxton equation on the line, {\it J. Math. Fluid Mech.}, \textbf{24} (1) (2022), 25.}

\bibitem{yin2004structure}
{\small\textsc{Z. Yin,} On the structure of solutions to the periodic Hunter-Saxton equation, {\it SIAM J. Math. Anal.}, \textbf{36} (1) (2004), 272--283.}

\end{thebibliography}
					\end{document}